\documentclass[10pt,twoside]{article}
\usepackage[a4paper,inner=24mm,outer=21mm,top=27mm,bottom=19mm,headheight=13pt,headsep=17pt]{geometry}
\usepackage{amsmath,amssymb,amsthm,indentfirst}
\usepackage{titlesec,fancyhdr,lastpage}
\usepackage[final]{microtype}
\usepackage{booktabs}
\usepackage[font=small,labelfont=sc,labelsep=period,skip=5pt]{caption}
\usepackage[hidelinks,bookmarksnumbered,hyperfootnotes=false]{hyperref}
\hypersetup{pdftitle={Perfect Matchings and Trifferent Codes},pdfauthor={Yubo Sun and Gennian Ge}}
\renewcommand{\le}{\leqslant}\renewcommand{\ge}{\geqslant}

\newcommand{\defeq}{\triangleq}

\titleformat{\section}[block]{\centering\normalfont\normalsize}{\thesection.}{1em}{\itshape}
\titleformat{\subsection}[block]{\normalfont\normalsize}{\thesubsection.}{1em}{\itshape}
\titlespacing{\section}{0pt}{15pt plus 3pt minus 3pt}{6pt}
\titlespacing{\subsection}{0pt}{12pt plus 3pt minus 2pt}{6pt}
\newtheoremstyle{paper}{7pt plus 2pt minus 2pt}{7pt plus 2pt minus 2pt}{\itshape}{1em}{\scshape}{.}{1em}{}
\newtheoremstyle{plainremark}{8pt plus 2pt minus 2pt}{8pt plus 2pt minus 2pt}{\normalfont}{1em}{\scshape}{.}{1em}{}
\theoremstyle{paper}
\newtheorem*{definition}{Definition}
\newtheorem{theorem}{Theorem}[section]
\newtheorem{lemma}[theorem]{Lemma}
\newtheorem{proposition}[theorem]{Proposition}
\theoremstyle{plainremark}
\newtheorem{remark}{Remark}

\renewenvironment{proof}[1][Proof]{%
  \par\pushQED{\qed}\addvspace{8pt plus 2pt minus 3pt}%
  \noindent\hspace*{1em}\textit{#1.}\quad\ignorespaces
}{%
  \popQED\par\addvspace{8pt plus 2pt minus 3pt}%
}
\numberwithin{equation}{section}
\allowdisplaybreaks[1]\clubpenalty=8000\widowpenalty=8000

\title{Perfect Matchings and Trifferent Codes}
\newcommand{\fundingnote}{This work was supported in part by the National Key Research and Development Program of China under Grant 2025YFC3409900, in part by the National Natural Science Foundation of China under Grant 12231014, in part by Beijing Scholars Program, in part by the Postdoctoral Fellowship Program and China Postdoctoral Science Foundation under Grant Number BX2026006, and in part by the China Postdoctoral Science Foundation under Grant 2026M802863.}
\author{Yubo~Sun%
\thanks{Yubo Sun (\href{mailto:ybsun@cnu.edu.cn}{\texttt{ybsun@cnu.edu.cn}}) is with the State Key Laboratory of Integrated Services Networks, Xidian University, Xi'an 710071, China, and with the Institute of Mathematics and Interdisciplinary Sciences, Xidian University, Xi'an 710126, China.}
and Gennian~Ge%
\thanks{Gennian Ge (\href{mailto:gnge@zju.edu.cn}{\texttt{gnge@zju.edu.cn}}) is with the School of Mathematical Sciences, Capital Normal University, Beijing 100048, China.}}
\date{}

\makeatletter
\renewcommand{\maketitle}{%
  \begingroup
    \renewcommand{\thefootnote}{\ensuremath{\ifcase\value{footnote}\or\ast\or\dagger\fi}}%
    \vspace*{-30pt}%
    {\centering
      {\Large\@title\par}
      \vspace{14pt}
      {\large\@author\par}}
    \vspace{4pt}%
    \begingroup
      \long\def\@makefntext##1{\noindent\ignorespaces##1}%
      \footnotetext[0]{\fundingnote}%
    \endgroup
    \long\def\@makefntext##1{%
      \noindent%
      \llap{\@makefnmark\kern.35em}\ignorespaces##1}%
    \@thanks
  \endgroup
  \setcounter{footnote}{0}%
}
\makeatother

\begin{document}
\thispagestyle{empty}
\suppressfloats[t]
\maketitle

\begin{center}\textsc{Abstract}\end{center}
\begingroup
\small\setlength{\baselineskip}{10.5pt}\leftskip=12pt\rightskip=12pt
\noindent
A ternary code is called trifferent if any three distinct codewords take three distinct values in some coordinate.
Let $T(n)$ denote the maximum size of a trifferent code of length $n$. Bhandari and Khetan proved that $T(n)=\Omega(1.162579^n)$. In this paper, we improve the exponential base by showing that $\liminf_{n\to\infty}T(n)^{1/n}\ge (8^8/9^7)^{1/8}=1.16984356\ldots\,$. More generally, we derive a lower bound on the asymptotic rate of $(q,3)$-hash codes for every fixed integer $q\ge3$. We identify the perfect matchings of a $q$-regular bipartite graph with $q$-ary sequences. In counting ordered triples that are not separated in any coordinate, each ordered pair of perfect matchings whose symmetric difference consists of $r$ cycles contributes exactly $3^r$ triples. Applying this counting formula to graphs of large girth yields the desired bound.
\par\endgroup

\section{Introduction}

\subsection{The trifference problem}

The trifference problem~\cite{KS} asks for the maximum size of a family of ternary sequences of length $n$ in which any three distinct members take all three values in some coordinate. Equivalently, we seek the largest set $S$ admitting $n$ maps to $\{1,2,3\}$ such that on each three-element subset of $S$ some map is injective.

For a positive integer $k$, let $[k]\defeq\{1,\dots,k\}$. For integers $q\ge3$ and $m\ge1$, a \emph{$q$-ary code} of length $m$ is a subset $\mathcal C\subseteq[q]^m$. If $\mathcal C$ is nonempty, its \emph{rate} is $(\log_q|\mathcal C|)/m$. Given $x,y,z\in[q]^m$, we say that $x,y,z$ are \emph{separated} in coordinate $i$ if $x_i,y_i,z_i$ are pairwise distinct. A code $\mathcal C\subseteq[q]^m$ is called a \emph{$(q,3)$-hash code} if any three distinct codewords are separated in at least one coordinate. Let $M_q(m)$ denote the maximum size of such a code and write $R_{q,3}\defeq\limsup_{m\to\infty}(\log_q M_q(m))/m$ for the asymptotic rate. In particular, a $(3,3)$-hash code is called a \emph{trifferent code}, and we write $T(n)\defeq M_3(n)$.

The classical probabilistic bound~\cite{FK} gives $R_{q,3}\ge B_{q,3}\defeq\frac12\log_q(q^2/(3q-2))$. 
For $q=3$, this yields an exponential base of $3/\sqrt7$. K\"orner and Marton~\cite{KM} showed $T(n)=\Omega((9/5)^{n/4})$ by concatenating a $(9,3)$-hash code with the tetracode, a trifferent code of length four and size nine. As observed by K\"orner and Simonyi~\cite[Section~2]{KS}, the same rate bound is implicit in the work of Elias~\cite{Elias}.
By finding large independent sets in locally sparse $3$-uniform hypergraphs, Han, Sun, and Ge~\cite[Theorem~1.1]{HSG} improved the lower bound to $T(n)=\Omega(\sqrt n(9/5)^{n/4})$. 
Recently, Yuan and Zhu~\cite[Theorem~3.2]{YZ} improved the exponential base $(9/5)^{1/4}$ by imposing a parity constraint on disjoint blocks of length $14$ over a nine-element alphabet. Independently, Bhandari and Khetan~\cite[Theorem~2.1]{BK} used overlapping blocks to obtain $T(n)=\Omega(1.162579^n)$.

\subsection{Main results}

Our first result improves the exponential base for trifferent codes.

\begin{theorem}\label{thm:ternary}
We have
\[
 \liminf_{n\to\infty}T(n)^{1/n}
 \ge \left(\frac{8^8}{9^7}\right)^{1/8}=1.16984356\ldots\,.
\]
\end{theorem}

Since $1.16984356<(8^8/9^7)^{1/8}$, we have $T(n)\ge1.16984356^n$ for all sufficiently large $n$. Table~\ref{tab:ternary} summarizes lower bounds $b$ on $\limsup_{n\to\infty}T(n)^{1/n}$ and the corresponding bounds $\log_3 b$ on $R_{3,3}$. We compute both columns from the exact expressions and round each value down to eight decimal places.

\begin{table}[t]
\centering
\caption{Lower bounds on the exponential base and rate of trifferent codes.}\label{tab:ternary}
\small
\setlength{\tabcolsep}{2.5pt}
\begin{tabular*}{\linewidth}{@{\extracolsep{\fill}}llrr@{}}
\toprule
Work & Method & $b$ & $\log_3 b$ \\
\midrule
Fredman and J. Koml\'os~\cite{FK} & Random selection and deletion & $1.13389341$ & $0.11437812$ \\
K\"orner and Marton~\cite{KM} & Concatenation & $1.15829218$ & $0.13375661$ \\
Han, Sun, and Ge~\cite{HSG} & Locally sparse hypergraphs & $1.15829218$ & $0.13375661$ \\
Yuan and Zhu~\cite{YZ} & Disjoint blocks & $1.15834415$ & $0.13379746$ \\
Bhandari and Khetan~\cite{BK} & Overlapping blocks & $1.16257900$ & $0.13711917$ \\
\midrule
\textbf{This paper (Theorem~\ref{thm:ternary})} & \textbf{Perfect matchings} & \textbf{1.16984356} & \textbf{0.14278926} \\
\bottomrule
\end{tabular*}
\end{table}

We shall derive Theorem~\ref{thm:ternary} from the following lower bound on $M_q(m)$ by taking $q=9$.

\begin{theorem}\label{thm:general}
For every fixed integer $q\ge3$, we have
\[
 \liminf_{m\to\infty}M_q(m)^{1/m}
 \ge\left(\frac{(q-1)^{q-1}}{q^{q-2}}\right)^{1/2}.
\]
\end{theorem}

We use the following consequence of the tetracode construction of K\"orner and Marton~\cite{KM}. It follows by replacing the nine symbols of a $(9,3)$-hash code by the nine codewords of the tetracode.

\begin{lemma}\label{lem:tetra}
For any positive integer $m$, we have $T(4m)\ge M_9(m)$.
\end{lemma}

\begin{proof}[Proof of Theorem~\ref{thm:ternary}]
Let $n\ge4$ and $m=\lfloor n/4\rfloor$. By appending $n-4m$ copies of a fixed symbol to each codeword and applying Lemma~\ref{lem:tetra}, we obtain $T(n)\ge T(4m)\ge M_9(m)$. Since $m/n\to1/4$, Theorem~\ref{thm:general} with $q=9$ yields
\[
 \liminf_{n\to\infty}T(n)^{1/n}
 \ge \left(\liminf_{m\to\infty} M_9(m)^{1/m}\right)^{1/4}
 \ge \left(\frac{8^8}{9^7}\right)^{1/8}.\qedhere
\]
\end{proof}

For $q\ge4$, Yuan and Zhu~\cite[Theorem~1.2]{YZ} proved that $R_{q,3}>B_{q,3}+(\log_q 2)/250000$, where we have expressed the rates in base $q$. For the same range of $q$, Theorem~\ref{thm:general} yields
\[
 \liminf_{m\to\infty}\frac{\log_q M_q(m)}{m}-B_{q,3}
 \ge\frac12\log_q\left(\left(3-\frac2q\right)\left(1-\frac1q\right)^{q-1}\right)
 \ge\frac12\log_q\frac{135}{128}.
\]
To see the second inequality, let $f(x)=\ln(3-2/x)+(x-1)\ln(1-1/x)$ for $x\ge4$. For $0<t<1$, we have
$-\ln(1-t)-t=\int_0^t u/(1-u)\,du\le t^2/(2(1-t))$. Taking $t=1/x$, we obtain
\[
 f'(x)=\frac{2}{x(3x-2)}+\ln(1-1/x)+\frac1x
 \ge\frac{x-2}{2x(x-1)(3x-2)}>0.
\]
Hence $f(q)\ge f(4)=\ln(135/128)$. In particular, $\frac12\log_q(135/128)>(\log_q 2)/250000$.

For an upper bound, observe that the coordinate maps of a $(q,3)$-hash code form a separating hash family of type $\{1,1,1\}$. For $m\ge2$ and $q\ge3$, the Johnson-type bound of Shangguan and Ge~\cite[Theorem~1.5]{SG} gives $M_q(m)\le q^{\lceil m/2\rceil}+q^{\lfloor m/2\rfloor}$. Thus $R_{q,3}\le1/2$. The gap between this upper bound and the lower bound on $R_{q,3}$ in Theorem~\ref{thm:general} is $\frac{q-1}{2}\log_q\frac{q}{q-1}<\frac{1}{2\ln q}$, since $\ln(1+x)<x$ for $x>0$.

\section{Perfect matchings and alternating cycles}\label{sec:cycles}

To prove Theorem~\ref{thm:general}, we associate a $q$-ary sequence with each perfect matching of a $q$-regular bipartite graph and count the triples of sequences that are not separated in any coordinate.

Let $G=(U,V,E)$ be a simple \emph{bipartite graph} with disjoint vertex sets $U=\{u_1,\ldots,u_m\}$ and $V=\{v_1,\ldots,v_m\}$. Each edge joins some $u_i\in U$ to some $v_j\in V$ and is denoted by $u_iv_j$. The \emph{degree} of a vertex is the number of edges incident with it. We say that $G$ is \emph{$q$-regular} if each vertex has degree $q$.

\begin{definition}
A subset $P\subseteq E$ is called a \emph{matching} if no two of its edges share an endpoint. A matching $P$ is called a \emph{perfect matching} of $G$ if each vertex in $U$ and each vertex in $V$ is incident with exactly one edge of $P$. Equivalently, $P=\{u_iv_{\pi(i)}:i\in[m]\}$ for some permutation $\pi$ of $[m]$ with $u_iv_{\pi(i)}\in E$ for all $i$.
\end{definition}

Suppose that $G$ is $q$-regular. For each $i\in[m]$, label the $q$ edges incident with $u_i$ by the elements of $[q]$ in an arbitrary order. We identify a perfect matching $P$ with the sequence $(x_1,\ldots,x_m)$, where $x_i$ is the label of the edge of $P$ incident with $u_i$. Conversely, every sequence in $[q]^m$ selects one edge at each $u_i$. These edges form a perfect matching if and only if their endpoints in $V$ are pairwise distinct. For example, let $m=q=3$ and label each edge $u_iv_j$ by $j$. Then $(2,3,1)$ corresponds to the perfect matching $\{u_1v_2,u_2v_3,u_3v_1\}$, whereas $(2,3,2)$ selects two edges incident with $v_2$ and hence does not correspond to a matching.

Let $\mathcal M$ denote the set of all perfect matchings of $G$. We call an ordered triple $(X_1,X_2,X_3)\in\mathcal M^3$ \emph{bad} if no coordinate separates the three corresponding sequences. Equivalently, at each vertex in $U$, at least two of the three matchings contain the same edge. We allow repetitions in a bad triple. Thus a subfamily of $\mathcal M$ is a $(q,3)$-hash code if and only if it contains no bad triple of distinct members.

A \emph{cycle} of length $\ell\ge3$ consists of $\ell$ distinct vertices joined in cyclic order by $\ell$ edges. For $P,Q\in\mathcal M$, the \emph{symmetric difference} $P\triangle Q$ consists of the edges in exactly one of $P$ and $Q$. Removing the common edges leaves each vertex with either no incident edge or exactly two, one from each matching. Starting with any edge of $P\triangle Q$ and following unused edges, we must return to the starting vertex since revisiting any other vertex would require a third edge. Hence $P\triangle Q$ is a union of vertex-disjoint \emph{alternating cycles}, on each of which the edges of $P$ and $Q$ alternate. Let $c(P,Q)$ denote the number of these cycles. In particular, $c(P,P)=0$.

For each cycle $C$ of $P\triangle Q$, replacing the edges of $P$ on $C$ by those of $Q$ yields another perfect matching. We call this operation \emph{switching} $P$ along $C$.

\begin{lemma}\label{lem:cycles}
There is a one-to-one correspondence between ordered bad triples of perfect matchings and ordered pairs $(P,Q)$ of perfect matchings with each cycle of $P\triangle Q$ assigned a label from $\{1,2,3\}$. Consequently, the number $Y$ of ordered bad triples satisfies
\begin{equation}\label{eq:cycles}
 Y=\sum_{P,Q\in\mathcal M}3^{c(P,Q)}.
\end{equation}
\end{lemma}

\begin{proof}
Let $(X_1,X_2,X_3)$ be an ordered bad triple. For each $i\in[m]$, let $e_i$ denote the unique edge incident with $u_i$ that belongs to at least two of $X_1,X_2,X_3$. We first show that $P\defeq\{e_1,\ldots,e_m\}$ is a perfect matching. Indeed, if two distinct edges $e_i$ and $e_j$ shared an endpoint in $V$, then by the pigeonhole principle at least one of $X_1,X_2,X_3$ would contain both $e_i$ and $e_j$, a contradiction. Thus the $m$ edges in $P$ have distinct endpoints in $V$ and hence cover all vertices in $V$.

Consider the multiset union of $X_1,X_2,X_3$, where each edge is counted with its multiplicity. Since every vertex has degree three and $P$ is a perfect matching, deleting two copies of each edge in $P$ leaves every vertex with degree one. Consequently, the remaining edges form a perfect matching $Q$. Each edge in $P\cap Q$ belongs to all three matchings, whereas each edge in $Q\setminus P$ belongs to exactly one of them.

Now fix a cycle $C$ of $P\triangle Q$. Since $X_j\subseteq P\cup Q$ for each $j\in[3]$ and no edge of $P\cup Q$ joins $C$ to a vertex outside $C$, the edges of $X_j$ on $C$ form a perfect matching of $C$. Once we choose one edge of $C$, we must skip the next edge and choose the one after it. Hence $X_j$ contains either all the edges of $P$ on $C$ or all the edges of $Q$ on $C$. Since each edge of $Q$ on $C$ occurs only once, exactly one of the three matchings, say $X_i$, contains these edges. We assign the label $i$ to $C$.

Conversely, given $P,Q$ and the labels, we obtain $X_i$ from $P$ by switching along all cycles labeled $i$, for each $i\in[3]$. Since the cycles are vertex-disjoint, each $X_i$ is a perfect matching. Every edge of $P$ belongs to at least two of the three matchings, so the resulting triple is bad. The edges occurring at least twice form $P$, and deleting two copies of each leaves $Q$. Moreover, on a cycle labeled $i$, only $X_i$ contains the edges of $Q$. Thus we recover both the ordered pair and the labels.

The two procedures are inverse to each other. For fixed $P,Q$, the $c(P,Q)$ cycles can be labeled independently in $3^{c(P,Q)}$ ways. In particular, when $P=Q$, we obtain only $(P,P,P)$. Summing over all ordered pairs yields~\eqref{eq:cycles}.
\end{proof}

\begin{remark}
In Lemma~\ref{lem:cycles}, $Q$ consists precisely of the edges occurring an odd number of times in $(X_1,X_2,X_3)$. Hence $Q$ is the unique fourth perfect matching for which each edge occurs an even number of times in the quadruple. Conversely, the first three members of any such quadruple form a bad triple, since at most two distinct edges occur at each vertex. In their work on estimating the permanent, Karmarkar, Karp, Lipton, Lov\'asz, and Luby~\cite{KKLLL} showed that a fixed union $P\cup Q$ with $c$ cycles arises from $2^c$ ordered pairs and $6^c$ such ordered quadruples. Their ratio gives the factor $3^c$ in~\eqref{eq:cycles}. By Lemma~\ref{lem:cycles}, the average of $3^{c(P,Q)}$ over all ordered pairs is $Y/|\mathcal M|^2$. This is also the ratio of the second moment of Chien's estimator~\cite{Chien} to the square of its mean.
\end{remark}

\section{Proof of Theorem~\ref{thm:general}}\label{sec:girth}

The \emph{girth} of a graph is the length of a shortest cycle. Since the cycles of $P\triangle Q$ are vertex-disjoint, a lower bound on the girth of $G$ gives an upper bound on $c(P,Q)$ and hence, by Lemma~\ref{lem:cycles}, on $Y$.

\begin{proposition}\label{prop:finite}
Let $G$ be a $q$-regular bipartite graph on $2m$ vertices with girth at least $g$, where $q\ge3$ and $g\ge4$. If $G$ has $L$ perfect matchings, then $M_q(m)\ge\frac56\sqrt L\,3^{-m/g}$.
\end{proposition}

\begin{proof}
For any $P,Q\in\mathcal M$, each cycle of $P\triangle Q$ contains at least $g$ vertices. Since these cycles are vertex-disjoint and $G$ has $2m$ vertices, we have $gc(P,Q)\le 2m$. It follows from Lemma~\ref{lem:cycles} that
\[
 Y=\sum_{P,Q\in\mathcal M}3^{c(P,Q)}
 \le L^2 3^{2m/g}.
\]
Since each unordered bad triple of distinct perfect matchings is counted exactly six times in $Y$, there are at most $Y/6$ such triples.

We may assume that $L\ge1$. Select each perfect matching independently with probability $p=L^{-1/2}3^{-m/g}$. Clearly, the expected number of selected matchings is $pL$. For each unordered bad triple of distinct matchings, the probability that all three matchings are selected is $p^3$. Hence the expected number of such triples among the selected matchings is at most $p^3Y/6$.

For each such triple, mark one of its three matchings. We then delete all marked matchings. Clearly, the number of deleted matchings is at most the number of such triples, and no bad triple of distinct matchings remains. Thus, the remaining matchings form a $(q,3)$-hash code of expected size at least $pL-p^3Y/6$, which implies that
\[
 M_q(m)\ge pL-\frac{p^3Y}{6}
 \ge pL-\frac{p^3}{6}L^2 3^{2m/g}
 =\frac56\sqrt L\,3^{-m/g}.\qedhere
\]
\end{proof}

For the girth, we use the following special case of a result of McKay, Wormald, and Wysocka~\cite[Corollary~3]{MWW}. For fixed $q$ and $g$, their condition $(q-1)^{2g-1}=o(2m)$ holds as $m\to\infty$.

\begin{lemma}\label{lem:girth}
Fix an integer $q\ge3$ and an even integer $g\ge4$. Let $G$ be chosen uniformly at random from all $q$-regular bipartite graphs with two prescribed vertex sets of size $m$ each. As $m\to\infty$, the probability that $G$ has girth greater than $g$ tends to $\exp\bigl(-\sum_{s=2}^{g/2}(q-1)^{2s}/(2s)\bigr)$.
\end{lemma}

For the number of perfect matchings, we use the following result of Schrijver~\cite[Corollary~1a]{Sch}.

\begin{lemma}\label{lem:schrijver}
Let $G$ be a $q$-regular bipartite graph on $2m$ vertices, where $q\ge3$. Then $G$ has at least $\bigl((q-1)^{q-1}/q^{q-2}\bigr)^m$ perfect matchings.
\end{lemma}

\begin{proof}[Proof of Theorem~\ref{thm:general}]
Fix $q\ge3$ and an even integer $g\ge4$. Since the limit in Lemma~\ref{lem:girth} is positive, for every sufficiently large $m$, there exists a $q$-regular bipartite graph on $2m$ vertices with girth greater than $g$. Applying Proposition~\ref{prop:finite} to such a graph and using Lemma~\ref{lem:schrijver}, we obtain
\[
 M_q(m)\ge \frac56\,3^{-m/g}\left(\frac{(q-1)^{q-1}}{q^{q-2}}\right)^{m/2}.
\]
Taking $m$th roots and letting $m$ tend to infinity, we obtain
\[
 \liminf_{m\to\infty} M_q(m)^{1/m}
 \ge 3^{-1/g}\left(\frac{(q-1)^{q-1}}{q^{q-2}}\right)^{1/2}.
\]
Letting $g$ tend to infinity through the even integers completes the proof.
\end{proof}

\begingroup
\footnotesize
\makeatletter
\renewcommand\@biblabel[1]{#1\hfill}
\makeatother

\endgroup
\end{document}